\documentclass[11pt]{amsart}

\usepackage{amsmath,amssymb,amsthm}
\usepackage{microtype}
\usepackage[colorlinks=true,
  linkcolor=black,
  citecolor=black,
  urlcolor=black]{hyperref}

\newtheorem{theorem}{Theorem}

\newtheorem{lemma}[theorem]{Lemma}
\newtheorem{example}[theorem]{Example}

\newcounter{theoremintro}
\newtheorem{theoremi}[theoremintro]{Theorem}
\newtheorem{corollaryi}[theoremintro]{Corollary}

\theoremstyle{remark}
\newtheorem{remark}[theorem]{Remark}

\theoremstyle{definition}
\newtheorem*{question*}{Question}

\title{Virtual C$^*$-selflessness}

\author{Jamie Bell}

\address[Jamie Bell]{Mathematical Institute, University of M\"unster, Einsteinstr. 62, 48149 M\"unster, Germany}

\email{jbell@uni-muenster.de}

\thanks{Funded by CRC 1442 (Project-ID 427320536) of the German Research Foundation (DFG), and by Germany's Excellence Strategy EXC 2044/2 (Project-ID 390685587, Mathematics M\"unster: Dynamics–Geometry–Structure)}



\begin{document}

\begin{abstract}
	We show that C$^*$-selflessness for countable discrete groups passes to finite-index subgroups. Conversely, if a finite-index subgroup is C$^*$-selfless, then the reduced group C$^*$-algebra of the ambient group is pure and has stable rank one, and is selfless precisely when the ambient group is ICC. Thus C$^*$-selflessness is invariant under abstract commensurability among countable ICC groups. The result follows from a general criterion for transferring strict comparison across finite-index conditional expectations, from which we also deduce that tracial selflessness passes to crossed products and fixed point algebras under strongly outer actions of finite groups.
\end{abstract}

\maketitle

\section{Introduction}

Since its introduction by Robert \cite{Rob25}, \emph{selflessness} has attracted significant attention from a great many authors as a means of accessing regularity for nonnuclear C$^*$-algebras. Since selfless C$^*$-algebras are always simple and admit at most one tracial state, a particularly natural class of examples to which the theory of selflessness applies is simple group C$^*$-algebras. These admit a unique tracial state and (when the group is nontrivial) are nonnuclear. We say that a group $G$ is \emph{C$^*$-selfless} if the reduced group C$^*$-algebra $C^*_\lambda(G)$ is selfless.\footnote{Throughout the article, selflessness for $C^*_\lambda(G)$ is always understood with respect to the canonical group tracial state.} 

By establishing selflessness for certain simple group C$^*$-algebras, Amrutam, Gao, Kunnawalkam Elayavalli and Patchell \cite{AGKP} resolved the longstanding question of whether $C^*_\lambda(F_2)$ has strict comparison, kicking off a rapid series of exciting developments  (\cite{Arimoto,AFS,BellSelfless,BruceGeffen,Cascioli,KP,LLV,MWYTree,MWYCAT,OmlandTwisted,OmlandBraid,Ozawa,RTV,VigRank,Vig,Yang}). Despite this significant progress, the following tantalising question first posed by Robert (cf.~\cite[Problem XCI]{STW}) remains open.  

\begin{question*}
	Let $G$ be a nontrivial countable discrete group. Is $C^*_\lambda(G)$ selfless if (and only if) $G$ is C$^*$-simple? 
\end{question*}

One natural approach to this question is to study permanence properties of selflessness, or related group-theoretic notions such as Ozawa's property PHP. This topic has also received much attention (\cite{FKOPGraph,GJKPR,GKPT,HKPR,HKR,Rob25}). 

Recall that a group is ICC if every nonidentity element has an infinite conjugacy class. The motivation for the present paper is the classical result that C$^*$-simplicity passes to finite-index subgroups and, conversely, an ICC group containing a finite-index C$^*$-simple subgroup is C$^*$-simple (see \cite[Proposition 19]{Harpe}). The analogous question for selflessness seems to have first appeared in Vigdorovich's work \cite{Vig}. It also arose in work of the author \cite{Bell} where this property is crucial for obtaining consequences for certain reduced crossed products. 

In lieu of a definitive answer to the aforementioned question, we give a direct proof of both permanence properties. 

\begin{theoremi}\label{T-A}
	Let $H \le G$ be countable discrete groups with $[G : H] < \infty$. If $C^*_\lambda(G)$ is selfless, then $C^*_\lambda(H)$ is selfless. Conversely, if $C^*_\lambda(H)$ is selfless, then $C^*_\lambda(G)$ is a finite direct sum of selfless C$^*$-algebras. In particular, it is pure and has stable rank one. In this case, $C^*_\lambda(G)$ is selfless if and only if $G$ is ICC.
\end{theoremi}

Theorem~\ref{T-A} combines with \cite[Theorem 4.3]{Bell} to show that every subodometer action of a countable C$^*$-selfless group on a metrisable Stone space has a selfless reduced crossed product. Theorem~\ref{T-A} also readily yields the following consequence. Recall that two groups $G$ and $H$ are abstractly commensurable if they admit isomorphic finite-index subgroups.

\begin{corollaryi}\label{C-B}
	Let $G$ and $H$ be abstractly commensurable countable discrete ICC groups. Then $C^*_\lambda(G)$ is selfless if and only if $C^*_\lambda(H)$ is selfless.
\end{corollaryi}

Our proof of Theorem~\ref{T-A} uses Robert's characterisation of tracial selflessness by strict comparison \cite[Theorem~3.1]{Rob25},
\cite[Theorem~1.1]{Converse}. The following theorem allows us to transfer strict comparison across a finite-index conditional expectation. We expect it to be of independent interest.

\begin{theoremi}\label{T-transfer}
	Let $B\subseteq A$ be a unital inclusion of C$^*$-algebras with $B$ infinite-dimensional. Suppose that $A$ has a faithful tracial state $\tau$ such that $\pi_\tau(A)''$ is a factor. Let $E : A \to B$ be a $\tau$-preserving conditional expectation of finite Pimsner--Popa index. If $B$ has strict comparison by $\tau|_B$, then $A$ has strict comparison by $\tau$. If $(B,\tau|_B)$ is selfless, then so is $(A,\tau)$.  
\end{theoremi}

Several cases of Theorem~\ref{T-A} were already known. For nontrivial linear groups, Vigdorovich's characterisation reduces the finite-index question to C$^*$-simplicity \cite[Theorem~1.2]{Vig}. Flores proved descent for Ozawa's property PHP \cite[Proposition~2.3]{Flores}, extending the extreme boundary
case of Flores, Klisse, \'O Cobhthaigh and Pagliero \cite[Proposition~2.2]{FKOPExt}; combined with Ozawa's work this yields one direction of Theorem~\ref{T-A} for groups with PHP \cite{Ozawa}. Amrutam, Klisse and Pagliero proved descent for inner C$^*$-selflessness \cite[Lemma~3.7]{AKP}. In the case of hyperbolic groups, Corollary~\ref{C-B} follows from a theorem of Basu and Flores on commensurated inclusions \cite[Theorem 3.3]{BF}. 

Theorem~\ref{T-transfer} also has the following immediate consequence for crossed products. Recall that an action on a unital C$^*$-algebra $A$ with a unique tracial state $\tau$ is \emph{strongly outer} if every nonidentity element acts by an outer automorphism of $\pi_\tau(A)''$.

\begin{corollaryi}\label{C-D}
	Let $(A,\tau)$ be a selfless unital tracial C$^*$-algebra with faithful trace, and let $\alpha : F\curvearrowright A$ be a strongly outer action of a finite group. Then $A\rtimes_\alpha F$ and $A^\alpha$ are selfless with respect to $\tau\circ E$ and $\tau|_{A^\alpha}$, respectively, where $E : A\rtimes_\alpha F\to A$ is the canonical expectation.
\end{corollaryi}

We prove Theorem~\ref{T-transfer} and Corollary~\ref{C-D} in Section 2 and Theorem~\ref{T-A} and Corollary~\ref{C-B} in Section~\ref{S-main}. In Section~\ref{S-examples} we give two applications of Theorem~\ref{T-A} and conclude with an example illustrating the necessity of the finite-index assumption.

\medskip
\noindent\textit{AI Declaration}. ChatGPT-6.2 Astra was used during the preparation of this work. Following a suggestion of the author to use the notion of finite-index conditional expectations to attack the problem in Theorem~\ref{T-A}, the proof of the crucial Theorem~\ref{T-transfer} was
supplied. Examples~\ref{E-buildings} and \ref{E-exponent} were also suggested by ChatGPT. The author subsequently verified the arguments and substantially revised the presentation of the manuscript. The author takes full responsibility for the content and accuracy of the paper.

\section{Strict comparison and finite-index expectations}\label{S-transfer}

For a unital tracial C$^*$-algebra $(A,\tau)$ with faithful trace, selflessness can be expressed by the existence of a trace-preserving embedding of the reduced free product $(A,\tau)*(C^*_\lambda(\mathbb Z),\tau_{\mathbb Z})$ into a norm ultrapower of $(A,\tau)$ extending the diagonal embedding of $A$ \cite[Theorem~2.6]{Rob25}. We use Robert's equivalent characterisation \cite[Theorem~1.1]{Converse}.

Write $\|x\|_{2,\tau}=\tau(x^*x)^{1/2}$ for the $2$-norm associated to a tracial state $\tau$. For
$a,b\in(A\otimes\mathcal K)_+$ we write $a\precsim b$ for Cuntz subequivalence and put
$d_\tau(a)=\lim_{k\to\infty}(\tau\otimes\operatorname{Tr})(a^{1/k})$, where $\operatorname{Tr}$ is the
unnormalised trace on $\mathcal K$. We say that $A$ has \emph{strict comparison by $\tau$} if
$d_\tau(a)<d_\tau(b)$ implies $a\precsim b$. For $a\in A_+$, $d_\tau(a)$ is the trace of the support
projection $s(a)$ in $\pi_\tau(A)''$. 

\begin{lemma}\label{L-approx}
	Let $A$ be a C$^*$-algebra and $\tau$ a faithful tracial state on $A$ such that $\pi_\tau(A)''$ is a $\mathrm{II}_1$ factor. If $a,b\in A_+$ satisfy $d_\tau(a) < d_\tau(b)$, there are a nonzero $f\in A_+$ and $x_n \in A_+$ such that $\|a - x_n\|_{2,\tau}\to 0$ and $x_n \oplus f \precsim b$ for all $n\in \mathbb{N}$.  
\end{lemma}

\begin{proof}
	Let $M = \pi_\tau(A)''$ and $D = \overline{bAb}$. It suffices to find orthogonal $c,f\in D_+$ with $f\ne 0$ such that $y_n^*cy_n$ converges in $2$-norm to $a$ for some $y_n \in A$. Indeed, in this case $y_n^*cy_n \oplus f \precsim c\oplus f \sim c + f\precsim b$.
	
	Write $\alpha = d_\tau(a) < d_\tau(b) = \beta$. The restriction of $\tau$ to $D$ has norm $\beta$, as can be seen from the approximate unit $(b/\|b\|)^{1/n}$. The weak closure of $D$ on its support is the diffuse corner $s(b)Ms(b)$. Applying \cite[Theorem 5.4]{Thiel} to this hereditary subalgebra yields $h\in D_+$ with spectrum $[0,\beta]$ on which $\tau$ induces the Lebesgue measure. Thus the trace of the spectral projection for any interval in $(0,\beta]$ is its length. 
	
	Put $t = (\beta - \alpha)/3$ and $f = h(t-h)_+$. Let $c = g(h)$, where $g$ is zero on $[0,t]$, one on $[2t,\beta]$ and linear in between. Then $fc = 0$ and $\tau(f) = \int_0^t r(t-r)\, dr > 0$. The projection $e = 1_{[2t,\beta]}(h)$ has trace $\beta - 2t > \alpha = \tau(s(a))$. Since $M$ is a $\mathrm{II}_1$ factor, $s(a)$ is Murray--von Neumann equivalent to a subprojection of $e$, i.e.\ there is $v\in M$ with $v^*v = s(a)$ and $ev = v$. Let $y = va^{1/2}$. Since $ce = e$, we have $cy = y$ and $y^*cy = a$. 
	
	By Kaplansky's density theorem, we may choose $y_n \in A$ with $\|y_n\| \le \|y\|$ and $\|y_n - y\|_{2,\tau} \to 0$. Then since $\|x_n - a\|_{2,\tau} \le 2\|y\|\|y_n - y\|_{2,\tau}$, $x_n = y_n^*cy_n$ converges to $a$ in $2$-norm. This completes the proof.
\end{proof}

A conditional expectation $E : A \to B\subseteq A$ has \emph{finite Pimsner--Popa index} if there exists $c \ge 1$ such that $x\le cE(x)$ for all $x\in A_+$ \cite{PP}. We use the equivalent formulation due to Frank and Kirchberg \cite[Theorem~1]{FK} that $KE - \operatorname{id}_A$ is completely positive for some possibly larger constant $K$. In particular, $X \le K(\operatorname{id}_{M_n}\otimes E)(X)$ for every $n$ and $X\in M_n(A)_+$. Watatani's finite quasi-basis condition for expectations is, in general, stronger \cite{Wat}.  

\begin{proof}[Proof of Theorem~\ref{T-transfer}]
	Suppose that $B$ has strict comparison by $\tau|_B$, and fix $a,b\in A_+$ with $d_\tau(a) < d_\tau(b)$. We first show that $a\precsim b$. Since $B$ is infinite-dimensional and $\tau$ is faithful, the factor $\pi_\tau(A)''$ is $\mathrm{II}_1$. By Lemma~\ref{L-approx}, there exist $0\ne f \in A_+$ and $x_j \in A_+$ such that $\|a - x_j\|_{2,\tau} \to 0$ and $x_j \oplus f \precsim b$ for every $j$. It remains to control the error in replacing $a$ by $x_j$. We do so by finding $0 \ne c\in B_+$ with $c\precsim f$. 
	
	Choose an integer $N > 1/d_\tau(f)$. Since $B$ is infinite-dimensional, it contains a self-adjoint element $h$ with infinite spectrum. Choose $N$ distinct points $t_1,\ldots,t_N\in\sigma(h)$ and nonnegative continuous functions $f_i$ with pairwise disjoint supports and $f_i(t_i)=1$. By functional calculus, each $f_i(h)$ is positive and nonzero, and $f_i(h)f_j(h)=(f_if_j)(h)=0$ for $i\ne j$. Their support traces sum to at most one, so one of them satisfies $d_\tau(f_i(h)) \le 1/N < d_\tau(f)$. With $K$ as in the index bound above, apply Lemma~\ref{L-approx} to $f_i(h),f$ and choose $x\precsim f$ with $K\|f_i(h)-x\|_{2,\tau} < \tau(f_i(h))$. For $r = (f_i(h)-x)_+$ we have $\tau(r) \le \|f_i(h) - x\|_{2,\tau}$ and $f_i(h)-x\le r\le KE(r)$. Thus $c = (f_i(h)-KE(r))_+ \in B$ satisfies $\tau(c) \ge \tau(f_i(h)) - K\tau(r) > 0$. Since $f_i(h) - KE(r) \le x$, it follows that $c\precsim x \precsim f$. Here and below we use the elementary fact that $u_+\precsim z$ whenever $u=u^*\leq z$ and $z\in A_+$.
	
Now fix $\varepsilon > 0$ and choose $j$ with $K\|a-x_j\|_{2,\tau} < \varepsilon d_\tau(c)$. Set $r = (a-x_j)_+$ and $z = (KE(r) - \varepsilon)_+ \in B_+$. Since $\varepsilon s(z) \le KE(r)$, we have 
\[
	d_\tau(z) \le K\tau(r)/\varepsilon \le K\|a - x_j\|_{2,\tau}/\varepsilon < d_\tau(c). 
\]		
Strict comparison in $B$ gives $z \precsim c$ (in $B$). Also $a-x_j \le r \le KE(r) \le \varepsilon 1 + z$, so $a - \varepsilon1 \le x_j + z$. Hence 
\[
	(a-\varepsilon)_+ \precsim x_j + z \precsim x_j \oplus z \precsim x_j \oplus f \precsim b.
\]
By R{\o}rdam's lemma, $a \precsim b$. 

The same argument applies to $M_m(B)\subseteq M_m(A)$ for every $m$. Indeed, strict comparison in $B$ is defined on its stabilisation, the index bound holds at every matrix level, and the tracial closure for $\mathrm{tr}_m\otimes\tau$ is the factor $M_m(\pi_\tau(A)'')$. Thus $A$ has strict comparison
by $\tau$ (see, for example, \cite[Lemma 2.14]{Evington}).
	
Now suppose $B$ is selfless. By \cite[Theorem~3.1]{Rob25}, $B$ has strict comparison, so the first assertion applies. For $0\ne b \in A_+$, choosing $\ell$ with $\ell d_\tau(b) > 1$ gives $1 \precsim b^{\oplus \ell}$, hence $A$ is simple. For any tracial state $\rho$ on $A$ and $x\in A_+$, applying \cite[Lemma 3.4(ii)]{NR} to $x$ and $\tau(x)1$ in both orders yields $\rho(x) = \tau(x)$. Thus $A$ is monotracial, and therefore selfless by \cite[Theorem 1.1]{Converse}.
\end{proof}

\begin{proof}[Proof of Corollary~\ref{C-D}]
	Write $M=\pi_\tau(A)''$. Since $\tau$ is the unique tracial state on $A$, it is $\alpha$-invariant and $M$ is a factor. The implementing unitaries form a quasi-basis for $E$, and the weak closure of $A\rtimes_\alpha F$ with respect to $\tau\circ E$ is $M\rtimes_{\bar\alpha}F$, where $\bar\alpha$ denotes the extension of $\alpha$ to $M$.

	To see that this is a factor, let $\sum_{g\in F}x_gu_g$ commute with $M$. Then $ax_g=x_g\bar\alpha_g(a)$ for all $a\in M$. Thus $x_g^*x_g$ and $x_gx_g^*$ are scalar, so if $x_g\neq0$, a scalar multiple of $x_g$ is a unitary implementing $\bar\alpha_g^{-1}$. By strong outerness only the scalar coefficient at the identity can remain.

	Theorem~\ref{T-transfer} now gives selflessness of $(A\rtimes_\alpha F,\tau\circ E)$. Put $p=|F|^{-1}\sum_{g\in F}u_g$. The map $a\mapsto ap$ identifies $A^\alpha$ with $p(A\rtimes_\alpha F)p$, and $(\tau\circ E)(ap)=\tau(a)/|F|$. The assertion for $(A^\alpha,\tau|_{A^\alpha})$ thus follows from \cite[Theorem~4.4]{Rob25}.
\end{proof}

\section{Proof of Theorem A}\label{S-main}

\begin{proof}[Proof of Theorem~A]
	Write $A = C^*_\lambda(G)$ and $B = C^*_\lambda(H)$, and choose coset representatives $g_1,\ldots, g_d$, where $d = [G:H]$. A C$^*$-selfless group is infinite and C$^*$-simple, hence ICC. If $G$ is infinite ICC, the $H$-conjugacy class of each $g\in G\setminus \{e\}$ is infinite, since the union of its $d$ conjugates by the $g_i$ is the $G$-conjugacy class of $g$. In particular, $H$ is infinite ICC. 
	
	The Fourier expectation $E : A \to B$ given by restricting Fourier coefficients to $H$ has Watatani index $d$ and coset basis $u_i = \lambda_{g_i}$ (see \cite[Theorem~3.4]{Khoshkam}). Indeed, writing $x = \sum_i u_i b_i$ with $b_i = E(u_i^*x)$ gives $E(x^*x) = \sum_i b_i^*b_i$, so $x^*x \le d E(x^*x)$ by Cauchy--Schwarz. 
	
	Suppose that $G$ is C$^*$-selfless. Let $D$ denote the Watatani basic construction for $E$, with projection $e_B(x) = E(x)$. In the coset basis, $u_i ce_B u_j^*$ for $c\in B$ is the matrix with $c$ in entry $(i,j)$ and zero elsewhere, so $D = M_d(B)$. Watatani's dual expectation $F : D \to A$ has finite index and satisfies $F(xe_By) = xy/d$ \cite[Section~2.3]{Wat}. It preserves the canonical traces, since 
	\[
		\tau_G(F(u_ice_Bu_j^*)) = d^{-1} \tau_G(u_icu_j^*) = d^{-1}\delta_{ij} \tau_H(c). 
	\]
	Since $H$ is infinite ICC, the tracial closure $M_d(L(H))$ is a factor. Theorem~\ref{T-transfer} now applied to $A\subseteq D$ gives selflessness of $D$, and \cite[Theorem~4.4]{Rob25} implies selflessness of its corner $B$. 

	Conversely, suppose that $H$ is C$^*$-selfless. Consider first the case where $G$ is ICC. The Fourier coefficients of any element of $L(H)' \cap L(G)$ are square summable and constant on $H$-conjugacy classes, hence vanish away from $e$. Thus $L(H)'\cap L(G) = \mathbb{C}1$ \cite[Remark~5.3]{LS}. The centre of the weak closure of any intermediate $B \subseteq C \subseteq A$ is contained in this relative commutant. Hence the restricted trace is factorial. Since $E|_C : C \to B$ satisfies the same index bound, Theorem~\ref{T-transfer} gives selflessness of $C$, including $C = A$. 
	
	To prove pureness and stable rank one for arbitrary $G$, let $K$ denote the set of elements of $G$ with a finite conjugacy class. This is a normal subgroup and since $H$ is ICC, $K\cap H = \{e\}$. Distinct elements of $K$ therefore lie in distinct $H$-cosets, so $|K| \le d$. 
	
	A central element of $L(G)$ has square-summable Fourier coefficients which are constant on each conjugacy class. They vanish off $K$, so $Z(L(G))\subseteq \mathbb{C}[K]\subseteq A$. Since $A$ is weakly dense in $L(G)$, this proves that $Z(A) = Z(L(G))$. In particular, $Z(A)$ is finite dimensional. 
	
	Fix a minimal central projection $p$ and write $t = \tau_G(p) > 0$. For the expectation $E : A\to B$, the equality $K\cap H = \{e\}$ implies that $E(p) = t1$ and so $E(pb) = tb$ for $b\in B$. Thus $b\mapsto pb$ identifies $B$ with $pB$, and its trace $\tau_H$ with the restriction of $\tau_p = t^{-1}\tau_G|_{pA}$. The map $E_p : pA \to pB$ defined by $E_p(x) = t^{-1}p E(x)$ is a conditional expectation satisfying $\tau_p(E_p(x)) = t^{-1}\tau_G(x) = \tau_p(x)$. For $x\in (pA)_+$, compressing $x \le dE(x)$ by $p$ implies $x \le dtE_p(x)$. Finally, the weak closure of $pA$ in its tracial representation is the factor $pL(G)$. Theorem~\ref{T-transfer} applies to $pB\subseteq pA$, since $pB$ is a trace-preserving copy of the selfless algebra $B$. 
	
	The minimal central projections sum to $1$, so $A$ decomposes as a finite direct sum of selfless tracial C$^*$-algebras. Each summand is pure and has stable rank one by \cite[Theorem~3.1]{Rob25} and \cite[Theorem 5.13]{APTV}. Since both properties are preserved under finite direct sums, this completes the proof. 
\end{proof}

\begin{remark}
The proof of Theorem~\ref{T-A} gives the slightly stronger conclusion that if $G$ is ICC and $C^*_\lambda(H)$ is selfless, then every intermediate C$^*$-algebra $C^*_\lambda(H)\subseteq C\subseteq C^*_\lambda(G)$ is selfless with respect to $\tau_G|_C$.
\end{remark}

\begin{proof}[Proof of Corollary~\ref{C-B}]
Choose isomorphic finite-index subgroups $G_1\leq G$ and $H_1\leq H$. The isomorphism $G_1\cong H_1$
induces a trace-preserving isomorphism $C^*_\lambda(G_1)\cong C^*_\lambda(H_1)$. If $C^*_\lambda(G)$ is selfless,
Theorem~\ref{T-A} gives selflessness first for $C^*_\lambda(G_1)$ and hence for $C^*_\lambda(H_1)$. Since $H$ is ICC, the converse direction of the same theorem gives selflessness of $C^*_\lambda(H)$. Interchanging $G$ and $H$ proves the assertion.
\end{proof}

\section{Examples}\label{S-examples}

In this section we discuss some examples of groups to which Theorem~\ref{T-A} naturally applies. 

\subsection{Lattices in affine buildings}

We first apply Theorem~\ref{T-A} to certain groups acting on affine buildings, building on work of Le Bars, Leibtag, and Vigdorovich \cite[Theorem~1.2]{LLV}. For the five buildings constructed by Titz Mite and Witzel \cite{TitzMiteWitzel}, the full automorphism group contains an involution that interchanges vertex types and fixes a point of the building. While the results of \cite{LLV} do not directly apply to such groups, Theorem~\ref{T-A} permits us to nevertheless derive C$^*$-selflessness.  

\begin{example}\label{E-buildings}
	Let $X$ be one of the five exotic $\widetilde{C}_2$-buildings of Titz Mite and Witzel. Then $C^*_\lambda(\operatorname{Aut}(X))$ is selfless.
\end{example}

\begin{proof}
Write $X=X_i^q$, $G=\operatorname{Aut}(X)$ and $\Gamma=\pi_1(Y_i^q)$, where $Y_i^q$ is the finite triangle complex with universal cover $X$. The deck action of $\Gamma$ is free and cocompact. Titz Mite and Witzel show that it preserves types and that $[G:\Gamma]$ is two for $q=2$ and eight for $q=3$ \cite[Theorem~A and pp.~1--2]{TitzMiteWitzel}. Since $X$ is locally finite and of type $\widetilde C_2$, \cite[Theorem~1.2]{LLV} gives selflessness of $C^*_\lambda(\Gamma)$. The type-swapping involution $s\in G$ exhibited by Titz Mite and Witzel fixes the midpoint of $[x,sx]$ for any $x\in X$.

It remains to check that $G$ is ICC. Its action on $X$ is cocompact, and each vertex stabiliser meets $\Gamma$ trivially, so has order at most $[G:\Gamma]$. The action is therefore proper. Since $X$ is an irreducible, locally finite affine building, \cite[Proposition~6.1 and Theorem~1.2]{CiobotaruLeBars} imply that $G$ is C$^*$-simple, hence ICC. Theorem~\ref{T-A} now gives selflessness of $C^*_\lambda(G)$.
\end{proof}

\subsection{Groups of even exponent}

Building on the recent work of Cascioli \cite[Theorem~A]{Cascioli}, we provide examples of C$^*$-selfless groups with bounded even exponent. 

\begin{example}\label{E-exponent}
	Let $m\ge 2$ and $n\ge 557$ with $n$ odd. Consider the order-two automorphism of the free Burnside group $B(m,n)$ determined by inverting generators. Then $G_{m,n} = B(m,n)\rtimes (\mathbb{Z}/2\mathbb{Z})$ is an infinite C$^*$-selfless group of exponent exactly $2n$. 
\end{example}

\begin{proof}
Write $B=B(m,n)$, $G=G_{m,n}$ and let $t$ denote the involution in the second factor of $G$. In the free group on $x_1,\ldots,x_m$, inverting the generators preserves the subgroup generated by all $n$th powers, so the substitution descends to an automorphism of $B$. Its square is the identity and it acts by $-I\ne I$ on $B_{\mathrm{ab}}=(\mathbb Z/n\mathbb Z)^m$. The group $B$ is infinite by \cite[Theorem~2.1]{ART} and C$^*$-selfless by \cite[Theorem~A]{Cascioli}.

Let $K$ be the normal subgroup of elements of $G$ with finite conjugacy class. Since C$^*$-selflessness implies that $B$ is ICC, $K\cap B=\{e\}$. Both subgroups are normal, so $[K,B]\subseteq K\cap B$ and $K$ centralises $B$. Every element outside $B$ has the form $bt$ with $b\in B$ and acts by $-I$ on $B_{\mathrm{ab}}$, since conjugation by $b$ acts trivially there. Hence $K=\{e\}$ and $G$ is ICC. The group $G$ is infinite since it contains $B$, and Theorem~\ref{T-A} gives selflessness of $C^*_\lambda(G)$ since $[G:B]=2$.

Finally, every square in $G$ lies in $B$, so the exponent divides $2n$. It is a multiple of both $2$ and $n$, since $t$ has order two and a free generator of $B$ has order $n$ already in $B_{\mathrm{ab}}$. As $n$ is odd, the exponent is exactly $2n$.
The involutions $t,tx_1,\ldots,tx_m$ generate $G$, so there is a surjection $B(m+1,2n)\twoheadrightarrow G$ sending the free generators to these involutions. Its kernel is nontrivial since a free generator in the source has order $2n$.
\end{proof}

\subsection{An infinite-index example}

The construction used in \cite{BellPure} shows that the finite-index assumption in Theorem~\ref{T-A} is necessary (\cite[p.~6]{Path}). 

\begin{example}\label{E-infinite}
	Let $\Gamma = (\mathbb{Z}/2\mathbb{Z})\wr F_2$. Then $F_2 \le \Gamma \le \Gamma * F_2$ are ICC groups for which $C^*_\lambda(F_2)$ and $C^*_\lambda(\Gamma * F_2)$ are selfless, while $C^*_\lambda(\Gamma)$ is not selfless. Both inclusions have infinite index. 
\end{example}

\begin{proof}
	The wreath product $\Gamma$ and the free product $\Gamma * F_2$ are ICC; see \cite[Corollary~4.2 and Example~5.15]{Preaux}. By \cite[Theorem~A]{AGKP}, $C^*_\lambda(F_2)$ is selfless, so $C^*_\lambda(\Gamma * F_2)$ is also selfless by \cite[Theorem 4.2]{Rob25}. Finally, $C^*_\lambda(\Gamma)$ has an ideal-quotient isomorphic to $\mathcal{K}$ \cite[Theorem~A]{BellPure}, hence is not pure and in particular not selfless.\footnote{For failure of selflessness alone, the nontrivial amenable normal subgroup already rules out C$^*$-simplicity of $\Gamma$.}
\end{proof}

%
%
%

\end{document}